\documentclass[11pt,a4paper,leqno]{amsart}

\usepackage[utf8]{inputenc}
\usepackage[T1]{fontenc}

\usepackage{amsmath}
\usepackage[foot]{amsaddr}
\usepackage{amssymb}
\usepackage{amsthm}

\usepackage{array}
\newcolumntype{M}[1]{>{\centering\arraybackslash}m{#1}}
\usepackage{booktabs}

\usepackage{cuted}
\usepackage{enumitem}

\usepackage{float}

\usepackage{graphicx} 

\usepackage[hidelinks, colorlinks=false]{hyperref}
\usepackage{cleveref}

\usepackage[normalem]{ulem}

\usepackage{tabularx}

\usepackage{marvosym}

\usepackage{xcolor}

\usepackage[margin=3cm,headsep=1.5cm,top=3.5cm]{geometry}

\newtheorem{theorem}{Theorem}

\newtheorem{assumption}[theorem]{Assumption}

\theoremstyle{definition}

\newtheorem{remark}[theorem]{Remark}
\newtheorem{example}[theorem]{Example}

\newcommand{\RR}{\mathbb{R}}
\newcommand{\R}{\mathbb{R}}

\newcommand{\scp}[2]{ \left \langle #1, #2 \right\rangle }

\newcommand{\eqb}{\begin{flalign}}
\newcommand{\eqe}{\end{flalign}}

\newcommand{\dt}{\frac{\partial}{\partial t}}

\allowdisplaybreaks

\begin{document}

\title[A coercivity framework for elliptic optimal control problems]{A coercivity framework for stability and numerical solution of elliptic optimal control problems}

\thanks{B.O. extends his gratitude to the Thüringer Graduiertenförderung for funding his scholarship.}

\author{Herbert Egger$^{1,2}$}
\author{Stefan Takacs$^1$}
\author{Benedikt Oppeneiger$^{3,4}$}
\address{$^1$Institute of Numerical Mathematics, Johannes-Kepler-University Linz, Austria.
}

\address{$^2$Johann Radon Institute for Computational and Applied Mathematics, Linz, Austria.}

\address{$^3$Optimization-based Control Group, Institute of Mathematics, Technische Universität Ilmenau, Germany.
}

\address{$^4$Junior Professorship Numerical Mathematics, Faculty of Mathematics, Technical University Chemnitz, Germany.}

\date{\today}

\begin{abstract}
We study linear-quadratic optimization problems in Hilbert spaces covering a wide class of applications, including the optimal control of partial differential equations or graph Laplacians. The well-posedness of the optimization problems and the associated optimality systems is established under coercivity conditions on certain operators, closely related to the control-theoretic concepts of stabilizability and detectability. Our abstract framework is motivated by infinite-dimensional systems that are controlled with a finite but possibly large number of actuators and sensors, which are sufficiently well distributed in space. For such problems, the coercivity conditions required for our analy\-sis hold locally and then also globally with constants independent of the problem size. Since we formulate the well-posedness in terms of coercivity conditions, well-posedness and all further results carry over immediately to finite-dimensional problems obtained by Galerkin approximation of the state equation. We will further show that the resulting problems can be solved efficiently via Krylov subspace methods with appropriate preconditioners, including approximate Riesz mappings and overlapping Schwarz methods without coarse solver. The latter is a direct consequence of the above-mentioned locality. The theoretical findings are further illustrated with numerical experiments.
\end{abstract}

\maketitle

\section{Introduction} 
\label{sec:intro}

We consider the well-posedness, stability, systematic discretization, and efficient numerical solution of optimization problems of the abstract form 
\begin{align}
&\min_{y,u} \|C y - g\|^2_{Z^*} + \|u\|^2_{U}  \label{eq:opt1}\\
&\,\text{s.t.} \quad A y = B u + f \quad \text{in } Y^*. \label{eq:opt2}
\end{align}
Here $A : Y \to Y^*$, $B: U \to Y^*$, and $C: Y \to Z^*$ are bounded linear operators between real Hilbert spaces $Y$, $U$, $Z$ and their duals, and $f \in Y^*$, $g \in Z^*$ are the data. 
Problems of this kind have been investigated intensively in the context of linear-quadratic optimal control and
PDE-constrained optimization; see 
\cite{Hinze2009,Lions1971,Troeltzsch2010} for extensive introductions to the field.
Our investigations are motivated, in particular, by the stabilization and control of distributed parameter systems using finite-dimensional measurements and control inputs; we refer to 
\cite{Azouani2014,Kunisch2019,Lunasin2017} for examples and results in this direction.

The analysis of problem \eqref{eq:opt1}--\eqref{eq:opt2} relies on the functional analytic framework of constrained optimization and the associated first-order optimality conditions. Introducing a Lagrange multiplier for the state equation \eqref{eq:opt2} leads to a
symmetric saddle-point system, whose well-posedness and stability can be
studied using the theory of mixed variational problems
\cite{Boffi2013,Brezzi1974}.
The numerical solution of the resulting optimality systems has
received considerable attention as well. Important developments include
structure-preserving discretization techniques
\cite{BeckerKappRannacher2000,Hinze2005,Vexler2025} and efficient iterative solvers based on block factorizations, Schur complements,
and operator preconditioning; see 
\cite{MardalWinther2011,PearsonStoll2013,ReesStollWathen2010,SchoeberlZulehner2007} for examples and \cite{BenziGolubLiesen2005} for a general survey. 
Related approximation and numerical solution questions for elliptic
problems with finite-dimensional or sparse controls are considered in
\cite{CasasClasonKunisch2012,Merino2020}.
Of particular relevance to the present work are robust preconditioners
for PDE-constrained optimization with limited observations
\cite{MardalNielsenNordaas2017} and recent work on robust
discretizations and iterative solvers for elliptic optimal control
\cite{LangerLoscherSteinbachYang2023,LangerLoscherSteinbachYang2024}.

\subsection*{Scope and outline of main results}

The present work adopts an abstract operator framework that allows us to address a broad class of such optimization problems. We give sufficient conditions for well-posedness and stability, systematic discretization
strategies, and efficient numerical methods for the solution of the associated optimality systems.
Let us briefly outline our approach and main results.

\subsubsection*{Uniform well-posedness}
In the present work, we do not assume that the state equation $A y = B u + f$ is uniquely solvable for the system state $y$, as is often done in the literature. 
Instead, we require that the augmented control and observation operators 
\begin{align} \label{eq:ass}
A + B R_U^{-1} B^* 
\quad \text{and} \quad 
A^* + C^* R_Z^{-1} C 
\qquad \text{are coercive on $Y$}.
\end{align}
Here $R_X : X \to X^*$ denotes the Riesz isomorphism on a Hilbert space $X$. 
These abstract conditions imply the stabilizability and detectability of the system $(A,B,C)$; see \Cref{rem:contr} below. 
Moreover, they guarantee feasibility of the constraint \eqref{eq:opt2} and coercivity of the objective~\eqref{eq:opt1} on the feasible set, and hence the well-posedness of the optimization problem. 
We refer to \cite{Lions1971,Troeltzsch2010} and \cite{Boffi2013} for the general context and related results. 

\subsubsection*{Preconditioned iterative solvers}
The optimal solution of the linear-quadratic optimization problem~ \eqref{eq:opt1}--\eqref{eq:opt2} can further be characterized equivalently via the KKT system
\begin{align} \label{eq:kkt}
\begin{pmatrix}
C^* R_Z^{-1} C & & A^* \\
& R_U & -B^*\\
A & -B & 
\end{pmatrix}
\begin{pmatrix} 
y \\ u \\ p 
\end{pmatrix}
= 
\begin{pmatrix} 
C^* R_Z^{-1} g \\ 0 \\ f
\end{pmatrix};
\end{align}
see~\cite{Boffi2013} for details. This problem may be written in compact form as 
\begin{align} \nonumber 
M x = b \qquad \text{in } X^*,
\end{align}
with operator $M : X \to X^*$, solution $x=(y,u,p)$, and product space $X=Y \times U \times Y$.
Under the conditions mentioned above, this linear system can be shown to be uniquely solvable and the KKT operator $M: X \to X^*$ to be an isomorphism, i.e., 
\begin{align} \label{eq:iso}
\gamma_M \|x\|_X \le \|Mx\|_{X^*} \le C_M \|x\|_X \quad \forall x \in X,
\end{align}
with positive constants $\gamma_M$, $C_M$ depending only on the bounds for the operators and the coercivity constants of~\eqref{eq:ass}; see \Cref{thm:wellposed}. 
Thus, the preconditioned KKT system 
\begin{align} \label{eq:pre}
R_X^{-1} M x = R_X^{-1} b 
\end{align}
is self-adjoint, indefinite, and well-conditioned with condition number $\kappa_M  \le  C_M / \gamma_M$. 
This allows us to apply preconditioned Krylov subspace methods, e.g., the minimal residual method, for the numerical solution of the optimality system \eqref{eq:kkt} and to prove quantitative convergence rates in a function space setting, including the infinite-dimensional case~\cite{BenziGolubLiesen2005,Elman2014}.

\subsubsection*{Discretization-independent stability and convergence}
A key property of the proposed framework is that condition \eqref{eq:ass}, and consequently also all results mentioned above, remain valid automatically for discretized optimization problems obtained by conforming Galerkin projection of \eqref{eq:opt1}--\eqref{eq:opt2} in appropriate subspaces $Y_h \subset Y$. In addition, also the constants in the stability estimate \eqref{eq:iso} and the bounds on the condition number $\kappa_M$ remain the same on the discretized level. In particular, the preconditioned minimal residual method \cite{Paige1975} can be shown to converge uniformly, i.e., independently of the discretization space $Y_h \subset Y$. We refer to \cite{MardalWinther2011,SchoeberlZulehner2007} for related results.

\subsubsection*{Uniform control of linear systems}
We will later demonstrate the applicability of these abstract results by considering two classes of model problems, namely the control of elliptic partial differential equations on complex domains and of systems described by discrete Laplacians over weighted graphs. 
For illustration of the main conditions and arguments, let us briefly discuss here the control of an elliptic boundary value problem 
\begin{alignat}{2} \label{eq:1d_1}
-y'' + c y &= f + \sum\nolimits_n \delta_{x_n} u_n \qquad && \text{in } (0,L), \\
y'(0)&=y'(L)= 0,  \label{eq:1d_2}
\end{alignat}
where $x_n \in (0,L)$, $n=1,\ldots,N$ are the spatial positions of the actuators and $\delta_{x_n}$ is the Dirac delta function. 
We aim to minimize a regularized tracking-type functional, i.e.
\begin{align} \label{eq:1d_3}
\min_{y,u} \sum\nolimits_m |y(z_m) - g_m|^2 + \sum\nolimits_n |u_n|^2 ,
\end{align}
\begin{figure}[ht!]
    \centering
    \includegraphics[width=.7\linewidth]{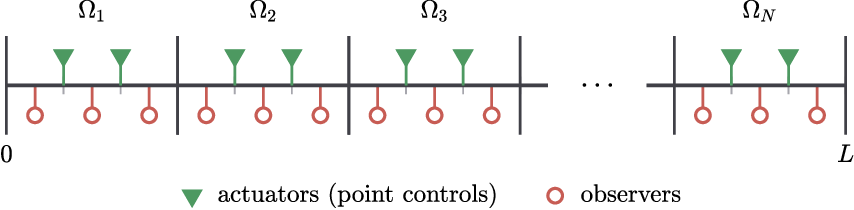}
    \caption{Exemplary geometry for our one-dimensional test problem.}
    \label{fig: 1DGeom}
\end{figure}%
where $z_m \in (0,L)$, $m=1,\ldots,M$ are sensor positions; see \Cref{fig: 1DGeom}.
Here, the state space $Y=H^1(0,L)$ is infinite dimensional, while the control and observation spaces $U=\RR^N$, $Z=\RR^M$ are finite dimensional.
We may allow for coefficients $c \le 0$, in which case the state system~\eqref{eq:1d_1}--\eqref{eq:1d_2} may, in general, not have a unique solution $y$. The coercivity conditions \eqref{eq:ass} can nevertheless be shown to hold if there are sufficiently many actuators and observers and if they are sufficiently well distributed.  
Moreover, the constants in these estimates can be shown to be independent of the domain size $L$,  for appropriate distributions of actuators and observers~\cite{Azouani2014,Kunisch2019}. 
The arguments mentioned before thus lead to 
\emph{domain-uniform} stability and numerical solvers; see \cite{Göttlich2026,Göttlich2025} for related results. 

\subsection*{Organization of the manuscript}
In Section~\ref{sec:2}, we introduce our assumptions and then present the analysis of the optimization problem~\eqref{eq:opt1}--\eqref{eq:opt2} and the corresponding KKT system~\eqref{eq:kkt}. 
Section~\ref{sec:3} summarizes the convergence analysis of the preconditioned minimal residual method in function spaces. 
In Section~\ref{sec:4}, we discuss the application of our results to elliptic optimal control problems in multiple space dimensions and graph Laplacians.
Numerical results illustrating our theoretical findings are presented in Section~\ref{sec:5}.

\section{Analysis of the optimal control problem}
\label{sec:2}

We use the following notation and elementary facts~\cite{Brezis2011,Yosida1980}.
Let $X$ be a real Hilbert space, $X^*$ its dual space, and $R_X : X \to X^*$ the Riesz isomorphism on $X$, defined by 
\begin{align*}
(x,y)_X = \langle R_Xx,y\rangle_{X^* \times X} \qquad \forall x,y \in X.
\end{align*} 
Here $(\cdot,\cdot)_X$ and $\langle \cdot , \cdot\rangle_{X^* \times X}$ are the scalar product on $X$ and the duality product on $X^* \times X$, respectively. 
We can then represent $\|x\|_X^2 = \langle R_X x,x \rangle_{X^* \times X}  $ and $\|x^*\|_{X^*}^2 = \langle R_X^{-1} x^* , x^* \rangle_{X \times X^*}$. 
For later reference, let us summarize the main assumptions required for our analysis.
\begin{assumption} \label{ass:1}
Let $Y$, $U$, $Z$ be real Hilbert spaces. Moreover assume that:
\begin{enumerate}[
  label=\textnormal{(A\arabic*)},   
  leftmargin=*,
  itemsep=0.5em,
  topsep=0.5em]
\item $A: Y \to Y^*$, $B: U \to Y^*$, $C: Y \to Z^*$ are bounded linear operators. Their norm bounds are denoted by $C_A$, $C_B$, and $C_C$, respectively.
\item The stabilizability operator $S := A + B R_U^{-1} B^*$ is coercive with constant $\gamma_S>0$, i.e.,
\begin{alignat*}{2}
\gamma_S \|y\|^2_Y &\le \langle Sy, y \rangle_{Y^* \times Y} \le C_S \|y\|^2_{Y} \qquad && \forall y \in Y.
\end{alignat*}
\item The detectability operator $D := A^* + C^* R_Z^{-1} C$ is coercive with constant $\gamma_D>0$, i.e.,
\begin{alignat*}{2}
\gamma_D \|y\|^2_Y &\le \langle Dy, y \rangle_{Y^* \times Y} \le C_D \|y\|^2_{Y} \qquad && \forall y \in Y.
\end{alignat*}
\end{enumerate}
\end{assumption}

We now establish the unique solvability of the optimal control problem~\eqref{eq:opt1}--\eqref{eq:opt2} and the well-posedness of the corresponding KKT system~\eqref{eq:kkt} encoding the first-order optimality.

\begin{theorem}
\label{thm:wellposed} 
Let Assumption~\ref{ass:1} hold. Then for any $f \in Y^*$ and $g \in Z^*$, the optimization problem \eqref{eq:opt1}--\eqref{eq:opt2} has a unique minimizer $(y,u) \in Y \times U$, which also amounts to the unique solution of the KKT system~\eqref{eq:kkt}. 
Moreover, the corresponding KKT operator $M : X \to X^*$ is an isomorphism and the estimates~\eqref{eq:iso} hold with positive constants $\gamma_M$, $C_M$ depending only on the bounds in Assumption~\ref{ass:1}.
\end{theorem}
\begin{proof}
Problem~\eqref{eq:opt1}--\eqref{eq:opt2} is a convex quadratic optimization problem with linear constraints. We establish existence and uniqueness of a KKT point, i.e., a solution to~\eqref{eq:kkt}; this then also corresponds to the unique solution of the minimization problem; see e.g.~\cite{Boffi2013}. 
The KKT system~\eqref{eq:kkt} can be written in a more compact form as 
\begin{align}
Q w + L^* p &= r \qquad \text{in } W^* \label{eq:spp1}\\
L w &= f \qquad \text{in } Y^* \label{eq:spp2}
\end{align}
with product space $W=Y \times U$. The definition of $Q$, $L$, $r$, and $w$ is clear from the context. 
We now show that this problem is uniquely solvable for any $r \in W^*$ and $f \in Y^*$, using arguments of linear saddle-point theory~\cite[Ch.~4]{Boffi2013}.

\smallskip
\noindent 
\textbf{Step~1.} 
Let $f \in Y^*$ be arbitrary. We consider the system
\begin{align*}
(A + B R_U^{-1} B^*) \, y_f = f \qquad \text{in } Y^*.
\end{align*}
By Assumption~(A2), the operator is coercive, which implies existence of a unique solution $y_f \in Y$ and $\|y_f\|_Y \le \frac{1}{\gamma_S} \|f\|_{Y^*}$; see~\cite[Eq.~(4.1.69)]{Boffi2013}. 
We then define $u_f = -R_U^{-1} B^* y_f \in U$ and note that $\|u_f\|_U \le C_B \|y_f\|_Y \le \frac{C_B}{\gamma _S} \|f\|_{Y^*}$. Then $w_f = (y_f,u_f)$ satisfies
\begin{align*} 
L w_f = A y_f - B u_f = f 
\qquad \text{and} \qquad 
\|w_f\|_W \le \frac{1+C_B}{\gamma_S} \|f\|_{Y^*}. 
\end{align*} 
This shows that the operator $L : W \to Y^*$ is surjective with inf-sup constant
\begin{align} \nonumber
\inf_{p \in Y} \sup_{w \in W} \frac{\langle L w, p \rangle_{Y^*\times Y}}{\|w\|_W\|p\|_Y} 
\ge \frac{\gamma_S}{1+C_B} =: \beta > 0.
\end{align}
Surjectivity of $L$ further implies that the feasible set in problem \eqref{eq:opt1}--\eqref{eq:opt2} is non-empty.

\smallskip
\noindent 
\textbf{Step~2.}
Let $w=(y,u)  \in N(L)$ be an element of the nullspace of $L$. We can observe that $0 = L w = A y - B u$, and hence $A y = B u$. Assumptions (A1) and (A3) then yield
\begin{align*}
\gamma_D \|y\|_Y^2 
&\le \langle A y + C^* R_Z^{-1} C y,y\rangle_{Y^* \times Y} \\
&\le \|B u\|_{Y^*} \|y\|_Y + \|C y\|_{Z^*}^2 
\le \frac{C_B^2}{2 \gamma_D} \|u\|_U^2 + \frac{\gamma_D}{2} \|y\|_Y^2 + \|C y\|_{Z^*}^2.
\end{align*}
By rearrangement of the terms, we obtain 
$\tfrac2{\gamma_D}\|C y\|_{Z^*}^2 + \tfrac{C_B^2}{\gamma_D^2} \|u\|_U^2 \ge \|y\|_Y^2$ and, consequently,
\begin{align}\nonumber
\langle Q w,w\rangle_{W^* \times W} 
= \|C y\|^2_{Z^*} + \|u\|_U^2 
\ge \alpha \, 
\big(\|y\|_Y^2 + \|u\|_U^2 \big) 
= \alpha \|w\|^2_W
\end{align}
with stability constant 
$\alpha=\min\{\frac{\gamma_D^2}{C_B^2+\gamma_D^2},\frac{\gamma_D}{2}\}$.
This shows that the operator $Q:W \to W^*$ is coercive on the nullspace $N(L) \subset W$. 
The argument also shows that the objective in \eqref{eq:opt1} is coercive on the feasible set defined by \eqref{eq:opt2}. 

\smallskip
\noindent 
\textbf{Step~3.}
An application of Brezzi's splitting Lemma (see e.g.~\cite{Brezzi1974} or \cite[Coro.~4.2.1]{Boffi2013})  
shows that the saddle-point problem \eqref{eq:spp1}--\eqref{eq:spp2} is well-posed.
By equivalence of the different formulations, we see that the KKT system \eqref{eq:kkt} and the optimization problem \eqref{eq:opt1}--\eqref{eq:opt2} are uniquely solvable as well, and that the operator $M:X \to X^*$ is an isomorphism. 
\end{proof}

\subsection*{Discussion of the assumptions}

Before closing this section, we would like to briefly discuss the relevance of our assumptions for well-posedness of the optimization problem, their stability under discretization, and their relation to control-theoretic concepts. 

\begin{remark}[Sufficiency and necessity for well-posedness]\label{rem:suff} $ $\\
By Theorem~\ref{thm:wellposed}, the assumptions (A1)--(A3) are sufficient to guarantee well-posedness of the KKT system \eqref{eq:kkt} and, hence, also of the optimization problem \eqref{eq:opt1}--\eqref{eq:opt2}.  As noted during the proof, condition (A2) guarantees surjectivity of the operator $L$ and feasibility of the constraint \eqref{eq:opt2} in the optimization problem, while assumption (A3) implies  ellipticity of $Q$ on the kernel of $L$, i.e., coercivity of the objective function in \eqref{eq:opt1} on the feasible set. \\
If condition (A1) holds and, in addition, the operator $A$ is assumed to be self-adjoint and non-negative, then one has $\|Ay\|_{Y^*}^2 \le C_A \langle A y,y \rangle_{Y^*\times Y}$; see~\cite[Lem.~4.2.1]{Boffi2013} for instance. This allows us to show that the conditions (A2) and (A3) are then also necessary for well-posedness of the problem and for the above implications to hold.
\end{remark}

\begin{remark}[Stability under Discretization] $ $\\
Conditions (A1)--(A3) remain valid if we replace $Y$ by a closed subspace $Y_h \subset Y$ and the spaces $U$ and $Z$ are not further approximated. 
As a consequence, also the assertions of Theorem~\ref{thm:wellposed} remain valid, i.e., the optimal control problem \eqref{eq:opt1}--\eqref{eq:opt2} and the saddle-point system \eqref{eq:kkt} remain uniformly well-posed under Galerkin discretization, and the corresponding KKT operators are uniformly well-conditioned.
This provides the basis for systematic discretization and efficient numerical solvers.
\end{remark}

\begin{remark}[Relation to control-theoretic concepts]\label{rem:contr} $ $\\
Let assumption (A1) hold and consider the linear dynamical system 
$-\dt y = A y + B u$ with input $u$, state $y$, and output $z = C y$.
The state system could amount to the weak form of a parabolic differential equation. 
Then $K_B = R_U^{-1} B^*$ is a bounded linear feedback operator, and condition (A2) implies that $A + B K_B$ is coercive and thus $-(A+BK_B)$ generates an exponentially stable semigroup~\cite{LaxMilgram1954,Pazy1983}. Hence (A2) implies \emph{exponential stabilizability} of the dynamical system.
In a similar manner, one can see that condition (A3) implies \emph{exponential detectability}; see \cite{CurtainZwart1995,Hespanha2009} for details.   
If $Y$ is finite dimensional and $A$ is self-adjoint and non-negative, then the conditions (A2) and (A3) can be seen to be also necessary for stabilizability and detectability, up to possible scaling of the norms of the spaces $U$ and $Z$.
\end{remark}

\section{Preconditioned Krylov solvers}
\label{sec:3}

In this section, we discuss the numerical solution of the preconditioned KKT system~\eqref{eq:pre} by iterative Krylov subspace methods. 
We define $T:=R_X^{-1}M$ and $c:=R_X^{-1}b$ for abbreviation. We rewrite the system \eqref{eq:pre} in the more compact form
\begin{equation}\label{eq:pre2}
    T x = c \qquad \text{in } X.
\end{equation}
From the properties of the operator $M$ and the Riesz isomorphism $R_X$, we see that 
\begin{align*} 
\langle T x,y \rangle_X 
&= \langle M x, y\rangle_{X^* \times X} 
= \langle x, M y\rangle_{X \times X^*} 
= \langle x, Ty\rangle_X,
\end{align*} 
so $T : X \to X$ is a linear and self-adjoint operator on $X$. In a similar manner, the estimates in \eqref{eq:iso} lead to the spectral bounds
\begin{align} \label{eq:iso2}
    \gamma_T \|x\|_X \le \|Tx\|_{X} \le C_T \|x\|_X \quad \forall x \in X
\end{align}
with the same constants $\gamma_T=\gamma_M$ and $C_T=C_M$ as stated in~\eqref{eq:iso}.
For the numerical solution of \eqref{eq:pre2} we can apply Krylov subspace methods. As a particular choice, we consider the \emph{minimal residual method}~\cite{Paige1975} which constructs a sequence of approximate solutions
\begin{align} \label{eq:min-res}
    x_k = \operatorname{arg\,min}_{x\in\mathcal K_k} \| T x - c \|_X, \quad k \ge 1, 
\end{align}
by minimizing the residual of \eqref{eq:pre2} over the Krylov space $\mathcal K_k := \mathrm{span}\,\{ c, T c, \dots, T^{k-1} c \}$.
The minima can be computed efficiently by an iterative process; see \cite[Ch.~2--3]{Greenbaum1997} or~\cite[Sec.~6.1]{Elman2014} for details.
Note that $\mathcal K_0=\{0\}$, and hence $x_0=0$. 
The convergence of this method can be analyzed using the spectral bounds~\eqref{eq:iso2} stated above. 
For later reference and convenience of the reader, we state and prove the corresponding convergence result in function spaces in detail. 
\begin{theorem}
\label{thm:minres}
Let $X$ be a real Hilbert space, $T: X \to X$ a bounded linear self-adjoint operator satisfying \eqref{eq:iso2}, and $c \in X$. Then the sequence $(x_k)_{k\in \mathbb N}$ defined by \eqref{eq:min-res} satisfies
\begin{align*}
\| T x_k - c \|_{X}	\le 2 \left( \frac{\kappa-1}{\kappa+1} \right)^{\left\lfloor \tfrac k2 \right\rfloor} \| T x_0 - c \|_{X}, \qquad k \ge 1
\end{align*}
with $\kappa = C_T/\gamma_T$ denoting the condition number of $T$. This guarantees a reduction of the residual (and equivalently the error) by any factor $\epsilon>0$ after at most $\mathcal O(\kappa \, |\mathrm{log}\, \epsilon|)$ steps.
\end{theorem}
\begin{proof}
\def\Tm{t_m}
To avoid technicalities, we assume $C_T > \gamma_T$ and $c \ne 0$, and then proceed almost verbatim to the finite dimensional case~\cite[Thrm.~6.13]{Elman2014}.
Since the operator $T$ is self-adjoint with respect to the scalar product $\scp{\cdot}{\cdot}_{X}$, its spectrum $\sigma(T)$ is real, and the spectral bound~\eqref{eq:iso2} implies that $\sigma(T) \subset \Sigma:= [-C_T,-\gamma_T] \cup [\gamma_T, C_T]$.
By definition~\eqref{eq:min-res}, the $k$th residual $r_k := T x_k - c$ satisfies
\begin{align*}
  \|r_k\|_X = \min_{p_k \in \mathcal P_k} \|p_k(T) \, r_0\|_X,
\end{align*}
where $\mathcal P_k$ is the set of all polynomials $p$ of degree $\le k$ with $p(0)=1$; see \cite[Eq.~(3.3)]{Greenbaum1997}. 
As an immediate consequence, we obtain
\begin{align*}
    \frac{\|r_k\|_X}{\|r_0\|_X}
    &
	\leq\min_{p_k \in \mathcal{P}_k}\|p_k(T)\|_{L(X)}
    =\min_{p_k \in \mathcal{P}_k}\sup_{\lambda \in \sigma (T)} |p_k(\lambda)|
    \leq
    \min_{p_k \in \mathcal{P}_k}\sup_{s \in \Sigma}|p_k(s)|.
\end{align*}
For the second step, we used the spectral mapping theorem for self-adjoint linear operators; see~\cite[Sec.~VII.1]{ReedSimon1}.
Following~\cite[Eq.~(3.13)]{Greenbaum1997}, we estimate the right hand side from above by choosing the particular polynomial $\hat{p}_k(s):=\Tm(q(s))/\Tm(q(0))$, where $\Tm$ denotes the Chebyshev polynomial of the first kind of degree $m:=\lfloor \frac{k}{2}\rfloor$
and $q:\Sigma\to [-1,1]$ a scaling given by $q(s):=1+\frac{2(s^2-\gamma_T^2)}{\gamma_T^2-C_T^2}$; see~\cite[Eq.~(3.13)]{Greenbaum1997}. 
Since $\hat{p}_k\in\mathcal{P}_k$, this allows us to estimate 
\begin{align*}
\min_{p_k \in \mathcal{P}_k}\sup_{s \in \Sigma}|p_k(s)| 
\le \sup_{s \in \Sigma}|\hat p_k(s)| 
\le 
2 \left(\frac{\kappa-1}{\kappa+1}\right)^{\lfloor \frac{k}{2}\rfloor}
\end{align*}
using basic properties of the Chebyshev polynomials; see~\cite[Eq.~(3.15)]{Greenbaum1997}.
Together with the previous estimate, this already yields the error bound of the theorem. The remaining claims follow immediately.
\end{proof}

\begin{remark}\label{rem: riesz blocks}
Let us briefly discuss the application of the previous theorem to the solution of the preconditioned KKT system~\eqref{eq:pre}, which amounts to the first-order optimality system for the optimal control problem \eqref{eq:opt1}--\eqref{eq:opt2}. 
Since the space $X = Y \times U \times Y$ has a product form in that case, the corresponding Riesz isomorphism $R_X$ has a block-diagonal structure
\begin{align*}
  R_X = \begin{pmatrix} R_Y & & \\ & R_U & \\ & & R_Y \end{pmatrix}.
\end{align*}
Its inverse can therefore be applied blockwise. 
We can further replace the Riesz operator $R_X$ by a spectrally equivalent symmetric coercive operator $R_{\tilde X}$. Doing so for the individual blocks amounts to replacing the norm on the respective function spaces by equivalent norms. Up to change in the constants, the assumptions and assertions of Theorem~\ref{thm:minres} remain valid verbatim under such modifications.
Under Assumption~\ref{ass:1}, the symmetrized versions of the stabilizability and detectability operators 
\begin{align}\label{eq: rd rs}
R_{D} = \operatorname{sym}(D) = \operatorname{sym}(A) + C^* R_Z^{-1} C 
\quad \text{and} \quad 
R_{S} = \operatorname{sym}(S) = \operatorname{sym}(A) + B R_U^{-1} B^* 
\end{align} 
are spectrally equivalent to $R_Y$ and can be used to define the block-diagonal preconditioner $R_{\tilde X}=\mbox{diag}(R_D, R_U, R_S)$, which is spectrally equivalent to $R_X$.  
Various choices of preconditioners will be further investigated numerically in Section~\ref{sec:5}.
\end{remark}

\section{Model Problems}
\label{sec:4}

To illustrate the applicability of our theoretical results, we now discuss two classes of model problems that fit into the abstract framework discussed in the previous sections. 

\subsection{Elliptic partial differential equations on complex domains} 
Let $\Omega \subset \RR^d$, $d \ge 1$, be some regular open set, i.e., $\text{int}(\text{cl}(\Omega))=\Omega$. We consider the optimal control problem 
\begin{align} \label{eq:ex1}
    \min_{y \in H^1(\Omega),\, u \in \RR^K} 
    \sum\nolimits_{k=1}^K \left(\left|\textstyle\int_{\omega_k} y \, dx - g_k\right|^2 + |u_k|^2\right)
\end{align}
subject to the elliptic boundary value problem
\begin{alignat}{2}    
-\Delta y &= f + \sum\nolimits_{k=1}^K \chi_{\omega_k} u_k \qquad &&\text{in } \Omega \label{eq:ex2}\\
    \partial_n y &= 0 \qquad &&\text{on } \partial\Omega. \label{eq:ex3}
\end{alignat}
Here, $\omega_k \subset \Omega$ are suitable subdomains and $\chi_{\omega_k}$ denote the corresponding characteristic functions.
This problem fits into the abstract framework of the previous sections with the spaces $Y=H^1(\Omega)$ and $U=Z=\RR^K$, which are equipped with their standard norms, i.e., $\|y\|_Y = \|y\|_{H^1(\Omega)}$, $\|u\|_U = \|u\|_{\ell^2}$ and $\|z\|_Z = \|z\|_{\ell^2}$.
The operators $A$, $B$, $C$ are then 
$\langle A y,w\rangle_{Y^* \times Y} = \int_\Omega \nabla y \cdot \nabla w \, dx$,
$\langle B u, y\rangle_{Y^* \times Y} = \sum_k u_k \int_{\omega_k} y \, dx$, and 
$(C y)_k = \int_{\omega_k} y \, dx$. 
Since the inputs and outputs are collocated in this example, we here further have $B^*=C$. 
Various generalizations concerning the differential equation and the observation and control operators could be considered. 
For the analysis of this elliptic optimal control problem, we make the following additional geometric assumptions. 
\begin{assumption}[Uniformity of the observation/control setup] 
\label{ass:2}
We assume that

\begin{enumerate}[
  label=\textnormal{(P\arabic*)},     
  leftmargin=*,
  itemsep=0.5em,
  topsep=0.5em]

\item $\Omega$ is partitioned into disjoint Lipschitz subdomains $\Omega_k \subset \Omega$ with $\overline{\Omega} = \bigcup\nolimits_{k=1}^K \overline{\Omega}_k$;

\item $\omega_k \subset \Omega_k$, $k=1,\ldots,K$ satisfy $|\omega_k| \le H$ and  a uniform Poincar\'e inequality, i.e.
\begin{align*} 
\|y\|_{L^2(\Omega_k)}^2 \le C_P \left( \|\nabla y\|^2_{L^2(\Omega_k)} + \left|\textstyle\int_{\omega_k} y \, dx \right|^2 \right).
\end{align*} 

\end{enumerate}

\end{assumption}
As illustrated in Figure~\ref{Fig: domains}, these conditions allow us to treat rather general, globally degenerate geometries $\Omega$. They do, however, encode a certain uniformity of the observation and control operators on local subdomains, which allows us to prove the following. 
\begin{theorem}
Let Assumption~\ref{ass:2} be valid. 
Then the conditions of Assumption~\ref{ass:1} hold with $C_A=1$, $C_B=C_C=\sqrt{H}$, $C_S=C_D=1+H$, and $\gamma_S=\gamma_D=1/(1+C_P)$.     
\end{theorem}
\begin{proof}
Linearity of the operators $A,B,C$ and the bound for the differential operator $A$ are trivial.
From the definition of the observation operator $C$, we further see that
\begin{align*}
\|Cy\|_{Z^*}^2 
&= \|C y\|_{\ell^2}^2 
= \sum\nolimits_k |\textstyle \int_{\omega_k} y \, dx|^2 \le \sum\nolimits_k |\omega_k| \textstyle \int_{\omega_k} |y|^2 \, dx 
\le H \|y\|_{H^1(\Omega)}^2.  
\end{align*}
This shows the bound for $C_C$. Since $B=C^*$, the same bound also holds for $C_B$, and the bounds for $C_S$ and $C_D$ follow immediately.  
For the coercivity estimates, we note that 
\begin{align*}
\langle Ay + B R_U^{-1} B^*y, y \rangle_{Y^* \times Y}
&= \|\nabla y\|^2_{L^2(\Omega)} + \|B^* y\|^2_{\ell^2} \\
&= \sum\nolimits_k \left(\|\nabla y\|^2_{L^2(\Omega_k)} +  |\textstyle \int_{\omega_k} y \, dx|^2 \right) \ge \frac{1}{1+C_P} \|y\|_{H^1(\Omega)}^2.
\end{align*}
Here we used the uniform local Poincar\'e inequalities in the second step and the fact that $\|y\|_{H^1(\Omega)}^2 = \sum_k \|y\|_{H^1(\Omega_k)}^2$ in the last step. 
This shows the bound for $\gamma_S$, and since $B=C^*$, the bound for $\gamma_D$ follows in the same manner.
\end{proof}
The simple geometric conditions stated in Assumption~\ref{ass:2} thus provide well-posedness of the optimal control problem and its Galerkin discretization as well as convergence of the preconditioned minimal residual method for the solution of the corresponding KKT systems. 
Let us emphasize that these results only depend on the geometric constants $C_P$ and $H$ appearing in assumption (P2); in particular, they are independent of the number~$K$ of subdomains and, hence, of the size and shape of the global domain $\Omega$.
Related \emph{domain-uniform} estimates have been derived in \cite{Göttlich2025}. 
\begin{example}[Repetitive cellular geometries]\label{example:geo} $ $ \\
A class of geometries satisfying~\Cref{ass:2} are cellular domains, i.e., geometries composed of subdomains that are parametrized using a geometry function, defined on one (or several) template domains. For ease of notation, we restrict ourselves to one single template domain $\Omega_T$ with control and observation domain $\omega_T \subseteq \Omega_T \subset \RR^3$ in the following. 
The subdomains $\Omega_k:=\Phi_k(\Omega_T)$ and $\omega_k:=\Phi_k(\omega_T)$ are parametrized with an injective geometry function $\Phi_k \in C^1(\overline{\Omega_T},\R^3)$ that is assumed to satisfy the uniform bounds
\begin{align}\label{eq: Phi bounds}
    \sup_{x\in \Omega_T} | D \Phi_k(x) | \le C_\Phi, \qquad 
    \inf_{x\in \Omega_T} \det D \Phi_k(x) \ge \gamma_\Phi > 0.
\end{align}
Provided that a condition analogous to (P2) holds for the template domain, 
i.e., 
\begin{align*}
\text{$|\omega_T|\le H'$ and
$\|y\|_{L^2(\Omega_T)}^2 \le C_P' \left( \|\nabla y\|^2_{L^2(\Omega_T)} + \left|\textstyle\int_{\omega_T} y \, dx \right|^2 \right)$,}
\end{align*}
geometries constructed using a parameterization satisfying~\eqref{eq: Phi bounds} automatically satisfy assumption (P2) with $H$ and $C_P$ only depending on $H'$, $C_P'$, $\gamma_\Phi$ and $C_\Phi$.

In \Cref{Fig: domains} below, we present two such geometries, where in both cases the template domain is just the unit cube: $\Omega_T = (0,1)^3$, $\omega_T=(1/3,2/3)^3$. 
\begin{figure}[ht!]
  \centering
  \includegraphics[width=0.3\linewidth]{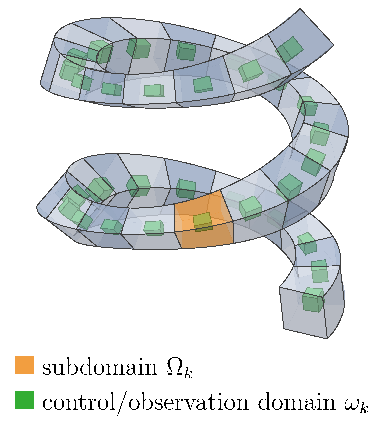} 
  \hspace*{10mm}
  \includegraphics[width=0.35\linewidth]{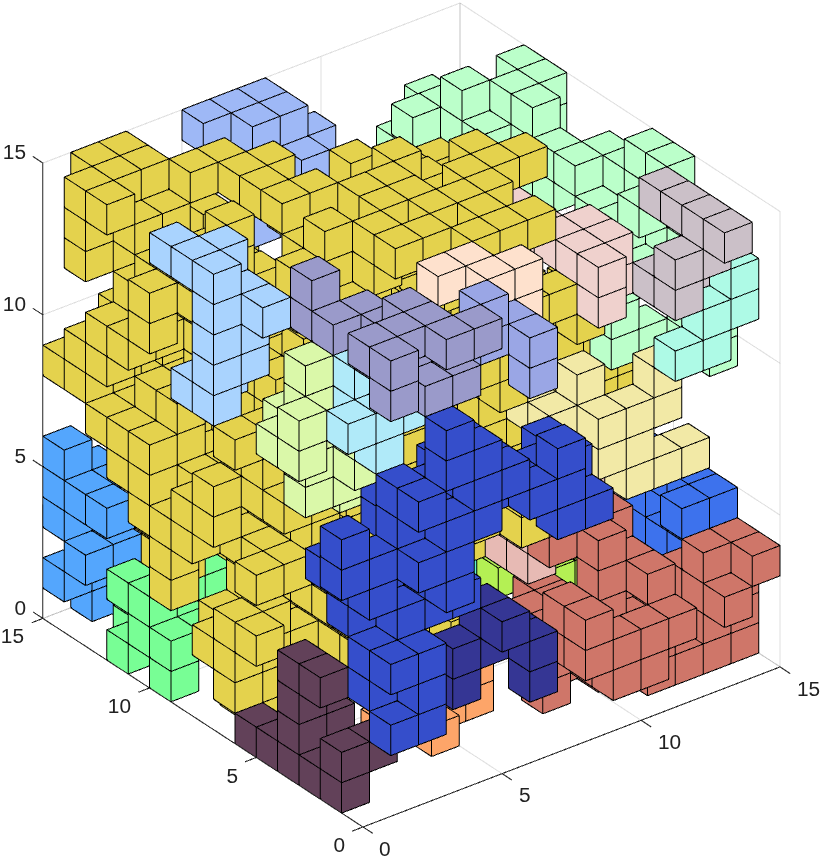}
  \caption{Examples of geometries satisfying \Cref{ass:2}.}
  \label{Fig: domains}
\end{figure}
The coil depicted on the left side is obtained using a parametrized curve and the associated moving frame (like Frenet–Serret frame or Bishop's rotation-minimizing frame).  
The domain depicted on the right side of \Cref{Fig: domains} shows the structure part of a porous medium, obtained by randomly selecting cubes in a regular mesh; path-connected subdomains are depicted with a different color each. Here, $\Phi_k$ is just a translation, so~\eqref{eq: Phi bounds} holds with $C_\Phi=\gamma_\Phi=1$.

\end{example}

\subsection{Weighted graph Laplacians}
\newcommand{\V}{\mathcal V}
\newcommand{\E}{\mathcal E}
\newcommand{\G}{\mathcal G}
\newcommand{\Nmax}{N_{\max}}
\newcommand{\Dmax}{D_{\max}}
\newcommand{\wmin}{w_{\min}}
As a second class of examples covered by our results, we consider the optimal control of systems described by discrete Laplacians on weighted graphs~\cite{Bapat2014}. The abstract setting discussed in the previous sections again applies under some general uniformity assumptions on the interconnection, observation, and control setup. 

Let $\G=(\V,\E)$ be a finite, undirected, weighted graph with vertex set $\V=\{1,\ldots,N\}$, edge set $\E \subset \{\{i,j\}: i,j \in \V, i \neq j\}$, and positive edge weights
$w_{ij}=w_{ji}>0$ for $\{i,j\} \in \E$. We assume that the graph is simple, i.e., it has no self-loops, but it is not necessarily connected. 
The associated weighted graph Laplacian
$A\in\RR^{N\times N}$ is defined by
\begin{align*}
A_{ij}=
\begin{cases}
0, & i\ne j,\ \{i,j\}\notin\E,\\
-w_{ij}, & i\ne j,\ \{i,j\}\in\E,\\
\textstyle\sum_{k \ne i} w_{ik},
& i=j.
\end{cases}
\end{align*}
It defines a symmetric and non-negative quadratic form on $Y=\RR^N$, i.e., 
\begin{align*}
y^\top A y
=
\sum\nolimits_{\{i,j\}\in\E}
w_{ij}(y_i-y_j)^2,
\qquad y\in\RR^N.
\end{align*}
We select subsets $\V_B = \{b_\ell : 1 \le \ell \le m\} \subset \V$ and $\V_C = \{c_\ell : 1 \le \ell \le n\} \subset \V$ of control and observation vertices, and introduce corresponding control and observation matrices $B \in \RR^{N \times m}$ and $C \in \RR^{n \times N}$ whose entries are given by 
\begin{align*}
B_{i\ell} = \begin{cases} 1, & i=b_\ell \\ 0, & \text{else} \end{cases} 
\qquad \text{and} \qquad 
C_{\ell j} = \begin{cases} 1, & j=c_\ell \\ 0, & \text{else}.\end{cases} 
\end{align*}
Hence $B^\top B=I_m$, $C C^\top = I_n$ and $B B^\top, C^\top C \in \RR^{N\times N}$ are diagonal orthogonal projections. 
We make the following uniformity assumptions on the geometric setup.

\begin{figure}[ht!]
\centering
\includegraphics[trim=0 50 0 30, clip, width=0.8\textwidth]{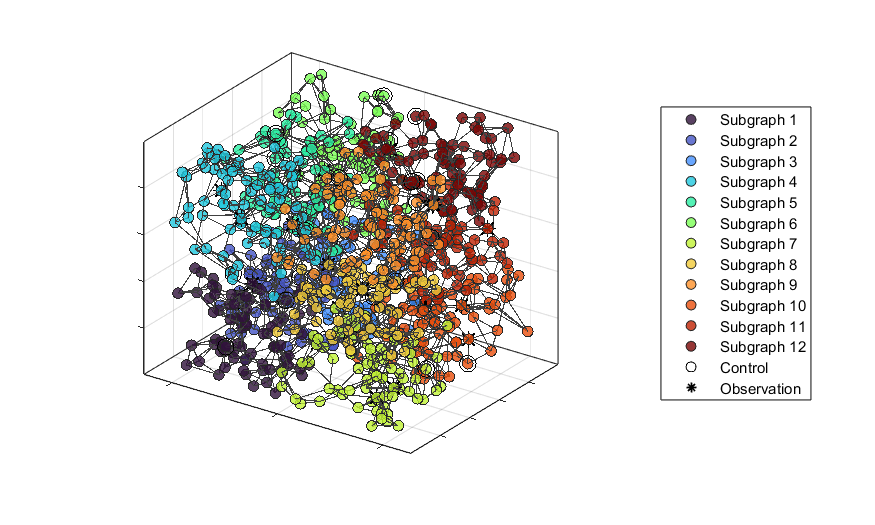} 
%
%
\caption{Weighted graph $\G=(\V,\E)$ with $960$ vertices decomposed into $K=12$ subgraphs $\G_k$ with vertex sets $\V_k$ depicted in different colors. Each subgraph contains $80$ vertices, $2$ control, and $2$ observation nodes.}
\label{fig:graph}
\end{figure}

\begin{assumption}[Uniform graph regularity, observation, and control setup] $ $\\
The vertex set of the graph $\G = (\V,\E)$ admits a non-overlapping partition
\begin{align*}
\V=\bigcup\nolimits_{k=1}^{K} \V_k,
\qquad \text{with} \qquad 
\V_{k}\cap\V_\ell=\emptyset
\quad \text{for } k \ne \ell.
\end{align*}
We denote by 
$\E_k=\{\{i,j\}\in\E:i,j\in\V_k\}$ the edges of the subgraph $\G_k=(\V_k,\E_k)$ induced on the vertex set $\V_k$. 
We further assume that there exist constants $\Nmax$, $\Dmax$, and $\wmin>0$, independent of $N$, such that the following conditions hold:
\begin{enumerate}[
  label=\textnormal{(G\arabic*)},   
  leftmargin=*,
  itemsep=0.5em,
  topsep=0.5em]
\item $w_{ij}\ge\wmin$ for all $\{i,j\} \in\E$ and 
$\max_{i\in\V} \sum_{j:\{i,j\}\in\E} w_{ij}
\le \Dmax$.
\item Every subgraph $\G_k = (\V_k,\E_k)$ is connected and 
$1\le |\V_k|\le \Nmax$ for all $k=1,\ldots,K$. 
\item 
Every subgraph contains at least one control and one observation vertex, i.e.,
\begin{align*}
\V_k\cap \V_B\ne\emptyset
\quad \text{and} \quad 
\V_k\cap \V_C\ne\emptyset, \qquad k=1,\ldots,K.
\end{align*}
\end{enumerate}
\end{assumption}
These conditions characterize the global interconnection structure and the uniformity of local subgraphs and the observation and control setup; see Figure~\ref{fig:graph} for an illustration.
They further allow us to establish the main assumptions (A1)--(A3) used in the abstract analysis developed in the previous sections.

\begin{theorem}[Uniform spectral bounds] 
Under the preceding assumptions, there exist constants
$\gamma_*>0$ and $C_*<\infty$, independent of $N$ and $K$,
such that
\begin{align*}
\gamma_* I
\le A+BB^\top \le C_* I 
\qquad \text{and} \qquad 
\gamma_* I
\le A+C^\top C\le C_* I.
\end{align*}
In particular, one may choose
$\gamma_*=
\min \big\{\frac{1}{2\Nmax},\frac{\wmin}{2\Nmax(\Nmax-1)} \big\}$ and $C_*=2\Dmax+1$.
\end{theorem}

\begin{proof}
We only prove the estimates for the matrix involving $B$ in detail. The corresponding bounds for the matrix involving $C$ follow with the same arguments. 

\medskip
\noindent
\textbf{Step 1: Uniform local coercivity.}
For each subgraph $\G_k=(\V_k,\E_k)$, let
$A_k$ denote its weighted graph Laplacian, and let
$B_k$ denote the corresponding local
control selection matrix.
We first establish a uniform lower bound for
$A_k+B_kB_k^\top$. To do so, consider a control vertex $p_k\in\V_k\cap\V_B$.
For any $i\in\V_k$, local connectivity provides a
path $P_{k,i}$ from vertex $p_k$ to vertex $i$ containing at most
$\Nmax-1$ edges. By writing $y_i-y_{p_k}$ as a
telescoping sum along this path and applying the
Cauchy--Schwarz inequality, we obtain
\begin{align*}
|y_i|^2 
\le 2|y_{p_k}|^2 + 2(\Nmax-1) \!\! \sum_{\{j,\ell\}\in P_{k,i}} |y_j-y_\ell|^2.
\end{align*}
Summing over the vertices $i\in\V_k$ and using $|\V_k|\le\Nmax$, we find that
\begin{align*}
\sum_{i\in\V_k}|y_i|^2
\le 2\Nmax |y_{p_k}|^2 + 2\Nmax(\Nmax-1) \!\! \sum_{\{j,\ell\}\in\E_k}| y_j-y_\ell|^2.
\end{align*}
By the uniform lower bound on the edge weights, we further see that
\begin{align*}
y^\top I_k y :=
\sum_{i\in\V_k}|y_i|^2
&\le 2\Nmax |y_{p_k}|^2 +\frac{2\Nmax(\Nmax-1)}{\wmin} \!\!\sum_{\{j,\ell\}\in\E_k} w_{j\ell}|y_j-y_\ell|^2\\
&\le c_*\big( y^\top B_kB_k^\top y+y^\top A_k y \big),
\end{align*}
with constant $c_*= \max\left\{ 2\Nmax,\, \frac{2\Nmax(\Nmax-1)}{\wmin} \right\}$.
This gives the lower bounds 
\begin{align*}
\gamma_* I_k
\le A_k+B_kB_k^\top,  \qquad 1 \le k \le K,
\end{align*}
with a uniform constant $\gamma_* = c_*^{-1}$ which is independent of the specific subgraph $\G_k$. 

\medskip
\noindent
\textbf{Step 2: Global coercivity.}
Let 
$$
A_{\mathrm{loc}} = \operatorname{diag}(A_1,\ldots,A_K)
$$
denote the block-diagonal Laplacian associated
with the internal edges of the subgraphs and 
$A_{\mathrm{int}}$ the Laplacian associated
with the edges connecting different subgraphs.
Then
$$
A=A_{\mathrm{loc}}+A_{\mathrm{int}}
\qquad \text{and} \qquad 
A_{\mathrm{int}}\ge0
$$
in the sense of positive semidefinite matrices.
Moreover,
$$
B B^\top=\operatorname{diag}
(B_1B_1^\top,\ldots,B_KB_K^\top).
$$
The local estimates from Step~1 thus immediately imply
\begin{align*}
A+BB^\top
&\ge A_{\mathrm{loc}}+BB^\top
\ge\gamma_* I,
\end{align*}
which yields the global lower spectral estimate for the matrix $A + B B^\top$.

\medskip
\noindent
\textbf{Step 3: Uniform upper bounds.}
The uniform global weighted degree assumption for the global graph $\G=(\V,\E)$ immediately implies that 
\begin{align*}
y^\top A y&=
\sum_{\{i,j\}\in\E}
w_{ij} (y_i-y_j)^2
\le 2\sum\nolimits_{i=1}^N
\big( \!\!\!
\sum_{j:\{i,j\}\in\E} w_{ij}
\big) \, |y_i|^2
\le 2\Dmax \|y\|_{\ell^2}^2.
\end{align*}
Since $B$ is a selection matrix, we further deduce that $y^\top BB^\top y\le\|y\|_{\ell^2}^2$. 
A simple combination with the previous estimate then yields 
\begin{align*}
A + B B^\top \le C_*I
\end{align*}
with constant $C_* = 2 \Dmax + 1$. 
This provides the spectral bounds for the matrix $A + B B^\top$. The bounds for $A + C^\top C$ follow with exactly the same arguments.
\end{proof}

\begin{remark}
The assumptions of the previous theorem imply
$m \ge K$ and $n \ge K$ actuators and observers, respectively. 
Since $
N=\sum_{k=1}^{K} |\V_k|
\le \Nmax K$, we also obtain
\[
m,n\ge \frac{N}{\Nmax}.
\]
Thus, the present construction requires a
positive fraction of the vertices to be controlled
and observed. 
The lower estimates only use edges internal to
the subgraphs. Edges connecting different
subgraphs may be arbitrary, provided the global
weighted degree bound remains valid.
The assumptions can also be relaxed by replacing
uniform local cardinality and the lower edge-weight
bound by uniform local pinned spectral gap
conditions.
\end{remark}

\section{Numerical validation}
\label{sec:5}

To illustrate our theoretical results, we now present some numerical tests for an elliptic optimal control problem posed over a coil-like domain; see the left side of \Cref{Fig: domains}. 

\subsection*{Geometric setup}
As outlined in \Cref{example:geo}, the overall domain $\Omega$ is composed of local domains $\Omega_k$, $k=1,\dots,K$, and the number $K$ of blocks can be varied, which allows us to increase the size of the domain $\Omega$ systematically. 
The subdomains $\Omega_k$ are aligned along the helix $\gamma(t) = (R\cos \tfrac{t\pi}{32}, R\sin \tfrac{t\pi}{32}, \frac{t}{16} )^\top$
with radius $R=\tfrac2\pi\sqrt{255}$ chosen such that this formula parametrizes the helix with respect to the arc length; the arc length of one winding is set to $64$.
The thickness of the tube varies along the centre line according to
$d(t) = \tfrac{2}{5}( 4 + \cos \tfrac{t\pi}{16}  )$, so it oscillates 
with two periods per winding.
The individual subdomains are then given by $\Omega_k=\Phi_k((0,1)^3)$ and $\omega_k=\Phi_k((1/3,2/3)^3)$, where
\begin{align*}
    \Phi_k(x_1,x_2,x_3) := \gamma(t)+d(t)\bigl((x_2-\tfrac12)n_1(t)+(x_3-\tfrac12)n_2(t)\bigr)
    \quad\mbox{using}\quad t:= 2(x_1+k-1)
\end{align*}
and the normal vectors $n_1$ and $n_2$ spanning the frame around $\gamma$ are defined using the rotation-minimizing frame of Bishop~\cite{Bishop1975} with initial normal $n_1(0) = (1,0,0)^\top$. For this choice, bounds of the form~\eqref{eq: Phi bounds} hold.

\subsection*{Model problem}
\begin{figure}[ht!]
    \centering
    \includegraphics[width=\linewidth]{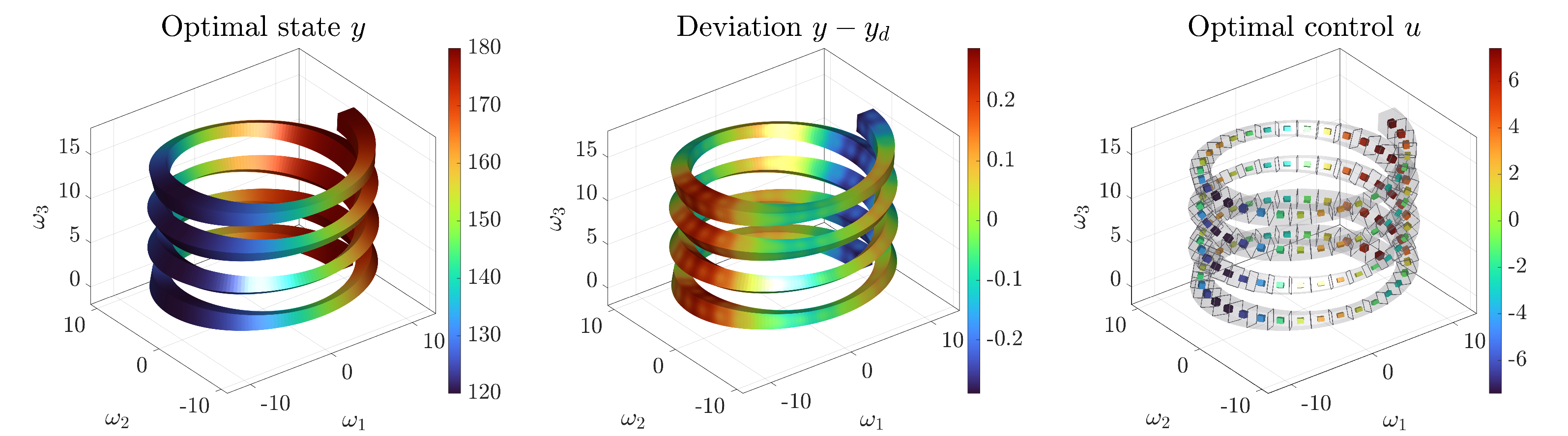
}
    \caption{Optimal state $y$, deviation $y-y_d$ and control with $K=128$ subdomains}
    \label{fig:solution}
\end{figure}

For this geometric setup, we consider the optimal control problem 
\begin{align*}
    & \min_{y \in H^1(\Omega),\, u \in \RR^K} 
     \sum\nolimits_{k=1}^K \left(\left|\textstyle\int_{\omega_k} y - y_d \,dx\right|^2 + \alpha |u_k|^2\right),
\end{align*}
subject to the elliptic boundary value problem
\begin{alignat}{2}    
-\Delta y &= \sum\nolimits_{k=1}^K \chi_{\omega_k} u_k \qquad &&\text{in } \Omega \nonumber\\
    \partial_n y &= 0 \qquad &&\text{on } \partial\Omega, \nonumber
\end{alignat}
where $\alpha=10^{-6}$ and
$y_d(\Phi_k(x)) = 150+30 \cos \big( \tfrac{\pi}{32} t \big)$ with $t=t(x_1)$ as above,
i.e., $y_d$ is constant on every cross section and prescribes one warmer and one cooler zone per winding.
This problem can be written in the abstract form considered in the last section using a weighted norm for the control space $U$.
In \Cref{fig:solution} we depict the solution of this problem for $4$ windings, which corresponds to $K=128$ subdomains.

One can observe that the optimal state follows the sinusoidal reference $y_d$ along the arc length closely, with a maximal deviation $|y-y_d|$ of about $0.3$, i.e., about $1\,\%$ of the amplitude of $y_d$. 
The optimal control has the same period (one winding) as the reference and its sign changes where $y_d$ crosses its mean value.
The additional smaller extrema of $u$ between the main peaks, which are depicted in orange and cyan at the front and the back of the coil, reflect the varying thickness of the tube, which oscillates twice per winding.

\subsection*{Numerical solution}
The KKT system~\eqref{eq:kkt} for this example was discretized using tetrahedral meshes that were obtained by mapping a structured mesh of the template domain, in which every cube of side length $h$ is divided into six tetrahedra, onto the coil. So the grid size $h$ always refers to the template domain.
For the numerical solution, we used a preconditioned MINRES solver as described in Section~\ref{sec:3}. 
The iterations were stopped when the preconditioned residual was reduced
by a factor of $\epsilon=10^{-8}$.
All algorithms and numerical tests were implemented in \textsc{Matlab}.

\subsection*{Mesh- and domain-independent performance}
In a first series of tests, we utilize a Riesz-type preconditioner $R_{\tilde X}^{-1}=\mbox{diag}(R_D^{-1}, R_U^{-1}, R_S^{-1})$ with $R_D$ and $R_S$ as in~\eqref{eq: rd rs}.
The results of the corresponding  computations are summarized in~\Cref{Tab: Riesz}. 
\begin{table}[ht!]
  \centering
    \begin{tabular}{rrr}
      \toprule
      $K$ & Dofs & Iter. \\
      \midrule
      256  & 75\,313   & 10 \\
      512  & 150\,577  & 10 \\
      1024 & 301\,105  & 10 \\
      2048 & 602\,161  & 10 \\
      4096 & 1\,204\,273 & 10 \\
      \bottomrule
    \end{tabular}
 \hspace*{10mm}
    \begin{tabular}{rrr}
    \toprule
    $h$ & Dofs & Iter.  \\
    \midrule
    $1/3$  & 6\,160     & 10  \\
    $1/6$  & 37\,681    & 10  \\
    $1/12$  & 259\,753   & 10  \\
    $1/24$ & 1\,920\,625  & 10 \\
    $1/48$ & 14\,754\,145 & 10  \\
    \bottomrule
  \end{tabular}
 \bigskip
   \caption{\label{Tab: Riesz}Number of iterations of Riesz-preconditioned MINRES for increasing domain sizes (left) and mesh refinement (right).}
\end{table}
For the simulations on the left side of the table, the grid size was fixed to $h=1/6$; each subdomain then consisted of $1296$ tetrahedra while we varied the number of subdomains $K$. 
As predicted by our analysis, the number of iterations is completely independent of the number $K$ of subdomains and thus of the domain size. 
For the simulations for the right side of \Cref{Tab: Riesz}, the number of subdomains was fixed to $K=128$ while the mesh size $h$ was varied.
One can clearly see that the number of iterations is also independent of the meshsize $h$, in perfect agreement with our theoretical investigations.

\subsection*{Domain-decomposition preconditioner}
The operators $R_D$ and $R_S$ are spectrally equivalent to the Riesz isomorphism for the $H^1$-norm, with constants independent of grid size and the size of the overall domain; see e.g.~\cite{Elman2014,SchoeberlZulehner2007}. 
They can be approximated uniformly by additive Schwarz preconditioners based on domain decomposition with generous overlap; see~\cite{Toselli2004}. 
For our numerical tests, we utilize a block-Jacobi preconditioner generated by (finite-element approximation of) the local subspaces 
\begin{align*}
  Y_k := \bigl\{ v \in H^1(\Omega) : v = 0 \text{ a.e.\ in } \Omega \setminus \bigl(\overline{\Omega_{k-1}}\cup\overline{\Omega_k}\cup\overline{\Omega_{k+1}}\bigr) \bigr\}, 
  \qquad k=1,\ldots,K.
\end{align*}
We set $\Omega_0=\Omega_{K+1}:=\emptyset$ for ease of notation. 
The simulations with this additive Schwarz preconditioner are presented in \Cref{Tab: Schwarz} and they were carried out with the same parameters as those in the previous tests.  
\begin{table}[ht!]
  \centering
    \begin{tabular}{rrr}
      \toprule
      $K$ & Dofs & Iterations \\
      \midrule
      256  & 75\,313   & 23 \\
      512  & 150\,577  & 22 \\
      1024 & 301\,105  & 22 \\
      2048 & 602\,161  & 22 \\
      4096 & 1\,204\,273 & 22 \\
      \bottomrule
    \end{tabular}
  \hspace*{10mm}
    \begin{tabular}{rrr}
    \toprule
    $h$ & Dofs & Iterations \\
    \midrule
    $1/3$  & 6\,160     & 23  \\
    $1/6$  & 37\,681    & 23  \\
    $1/12$  & 259\,753   & 24  \\
    $1/24$ & 1\,920\,625  & 24  \\
    $1/48$ & 14\,754\,145 & 24  \\
    \bottomrule    
  \end{tabular}
\bigskip
  \caption{\label{Tab: Schwarz}Number of iterations of MINRES with additive Schwarz preconditioner for increasing domain sizes (left) and mesh refinement (right).}
\end{table}
The number of MINRES iterations here is about twice as large as for the Riesz preconditioner; compare with \Cref{Tab: Riesz}). 
This is to be expected, since the additive Schwarz preconditioner only approximates the inverse of the Riesz operator by local solves on the overlapping subdomains. As before, the number of iterations is, however, independent of both the number of subdomains (left) and the mesh size (right).

\section{Conclusions}

In the present paper, we developed an abstract framework for the analysis and numerical solution of linear-quadratic optimal control problems in Hilbert spaces. General coercivity assumptions on augmented control and observation operators allowed us to ensure well-posedness of both the optimization problem and the corresponding KKT system, even when the state equation is not uniquely solvable. 
The setting is general enough to cover a wide class of elliptic optimal control problems on complex domains and weighted graphs.
Moreover, the assumptions for our analysis are inherited automatically by conforming Galerkin discretizations, yielding discretization-independent stability estimates and uniform convergence rates for preconditioned iterative solvers.

Future work could address weaker control and observation assumptions and their implications for actuator and sensor placement~\cite{Azouani2014,Kunisch2019}. 
Robustness with respect to regularization and operator coefficients also merits
further study; related preconditioning results for limited observations
are given in \cite{MardalNielsenNordaas2017}. 
Considering domain decomposition preconditioners, it would be worth while to study in more detail the effects of overlap and geometry, multiplicative variants, and parallel implementation~\cite{Toselli2004}.
The present analysis could further be complemented by error estimation and
adaptive refinement, building on work for elliptic optimal control
\cite{BeckerKappRannacher2000,VexlerWollner2008}. Extensions to control and state constraints could draw on variational discretization
\cite{Hinze2005} and preconditioning of constrained optimality systems
\cite{SchielaUlbrich2014,PorcelliSimonciniTani2015}.
Finally, extensions to parabolic problems could build on space-time
discretization and error analysis
\cite{MeidnerVexler2008a,MeidnerVexler2008b} and robust space-time
methods \cite{LangerSteinbachYang2024}. More general elliptic operators
and further experiments on graph families would also broaden the scope
of the framework.


\bigskip 

\subsection*{Declaration of AI Use}
Free versions of OpenAI’s GPT-6 and Google's Gemini 4 have been used for typesetting, proof-checking, figure generation, referencing, text improvements, and typographical corrections. The authors verified the mathematical content and are responsible for the final manuscript.


\begin{thebibliography}{10}

\bibitem{Azouani2014}
A.~Azouani and E.~S. Titi.
\newblock Feedback control of nonlinear dissipative systems by finite determining parameters -- a reaction-diffusion paradigm.
\newblock {\em Evol. Equat. Cont. Theory}, 3:579--594, 2014.

\bibitem{Bapat2014}
R.~B. Bapat.
\newblock {\em Graphs and Matrices}.
\newblock Universitext. Springer, 2014.

\bibitem{BeckerKappRannacher2000}
R.~Becker, H.~Kapp, and R.~Rannacher.
\newblock Adaptive finite element methods for optimal control of partial differential equations: Basic concept.
\newblock {\em SIAM J. Contr. Optim.}, 39:113--132, 2000.

\bibitem{BenziGolubLiesen2005}
M.~Benzi, G.~H. Golub, and J.~Liesen.
\newblock Numerical solution of saddle point problems.
\newblock {\em Acta Numer.}, 14:1--137, 2005.

\bibitem{Bishop1975}
R.~L. Bishop.
\newblock There is more than one way to frame a curve.
\newblock {\em Amer. Math. Monthly}, 82:246--251, 1975.

\bibitem{Boffi2013}
D.~Boffi, F.~Brezzi, and M.~Fortin.
\newblock {\em Mixed Finite Element Methods and Applications}.
\newblock Springer, Berlin, Heidelberg, 2013.

\bibitem{Brezis2011}
H.~Brezis.
\newblock {\em Functional Analysis, Sobolev Spaces and Partial Differential Equations}.
\newblock Springer, New York, 2011.

\bibitem{Brezzi1974}
F.~Brezzi.
\newblock On the existence, uniqueness and approximation of saddle-point problems arising from lagrangian multipliers.
\newblock {\em R.A.I.R.O. Anal. Numer.}, 8:129--151, 1974.

\bibitem{CasasClasonKunisch2012}
E.~Casas, C.~Clason, and K.~Kunisch.
\newblock Approximation of elliptic control problems in measure spaces with sparse solutions.
\newblock {\em SIAM J. Contr. Optim.}, 50:1735--1752, 2012.

\bibitem{CurtainZwart1995}
R.~F. Curtain and H.~Zwart.
\newblock {\em An Introduction to Infinite-Dimensional Linear Systems Theory}.
\newblock Springer, 1995.

\bibitem{Elman2014}
H.~C. Elman, D.~J. Silvester, and A.~J. Wathen.
\newblock {\em Finite Elements and Fast Iterative Solvers: With Applications in Incompressible Fluid Dynamics}.
\newblock Oxford University Press, 2014.

\bibitem{Göttlich2026}
S.~G{\"o}ttlich, B.~Oppeneiger, M.~Schaller, and K.~Worthmann.
\newblock Spatial exponential decay of perturbations in optimal control of general evolution equations.
\newblock {\em ESAIM Control Optim. Calc. Var.}, 32:11, 2026.

\bibitem{Göttlich2025}
S.~G{\"o}ttlich, M.~Schaller, and K.~Worthmann.
\newblock Perturbations in {PDE}-constrained optimal control decay exponentially in space.
\newblock {\em ESAIM Control Optim. Calc. Var.}, 31:27, 2025.

\bibitem{Greenbaum1997}
A.~Greenbaum.
\newblock {\em Iterative Methods for Solving Linear Systems}.
\newblock SIAM, Philadelphia, 1997.

\bibitem{Hespanha2009}
J.~P. Hespanha.
\newblock {\em Linear Systems Theory}.
\newblock Princeton University Press, 2009.

\bibitem{Hinze2005}
M.~Hinze.
\newblock A variational discretization concept in control constrained optimization: The linear-quadratic case.
\newblock {\em Comput. Optim. Appl.}, 30:45--61, 2005.

\bibitem{Hinze2009}
M.~Hinze, R.~Pinnau, M.~Ulbrich, and S.~Ulbrich.
\newblock {\em Optimization with {PDE} Constraints}.
\newblock Springer, Dordrecht, 2009.

\bibitem{Kunisch2019}
K.~Kunisch and S.~S. Rodrigues.
\newblock Explicit exponential stabilization of nonautonomous linear parabolic-like systems by a finite number of internal actuators.
\newblock {\em ESAIM Control Optim. Calc. Var.}, 25:67, 2019.

\bibitem{LangerLoscherSteinbachYang2023}
U.~Langer, R.~L{\"o}scher, O.~Steinbach, and H.~Yang.
\newblock Robust finite element discretization and solvers for distributed elliptic optimal control problems.
\newblock {\em Comput. Meth. Appl. Math.}, 23:989--1005, 2023.

\bibitem{LangerLoscherSteinbachYang2024}
U.~Langer, R.~L{\"o}scher, O.~Steinbach, and H.~Yang.
\newblock Mass-lumping discretization and solvers for distributed elliptic optimal control problems.
\newblock {\em Numer. Lin. Alg. Appl.}, 31:e2564, 2024.

\bibitem{LangerSteinbachYang2024}
U.~Langer, O.~Steinbach, and H.~Yang.
\newblock Robust space-time finite element methods for parabolic distributed optimal control problems with energy regularization.
\newblock {\em Adv. Comput. Math.}, 50:24, 2024.

\bibitem{LaxMilgram1954}
P.~D. Lax and A.~N. Milgram.
\newblock Parabolic equations.
\newblock In L.~Bers, S.~Bochner, and F.~John, editors, {\em Contributions to the Theory of Partial Differential Equations}, pages 167--190. Princeton University Press, 1954.

\bibitem{Lions1971}
J.-L. Lions.
\newblock {\em Optimal Control of Systems Governed by Partial Differential Equations}.
\newblock Springer, Berlin, Heidelberg, 1971.

\bibitem{Lunasin2017}
E.~Lunasin and E.~S. Titi.
\newblock Finite determining parameters feedback control for distributed nonlinear dissipative systems---a computational study.
\newblock {\em Evol. Equat. Contr. Theory}, 6:535--557, 2017.

\bibitem{MardalNielsenNordaas2017}
K.-A. Mardal, B.~F. Nielsen, and M.~Nordaas.
\newblock Robust preconditioners for {PDE}-constrained optimization with limited observations.
\newblock {\em BIT Numer. Math.}, 57:405--431, 2017.

\bibitem{MardalWinther2011}
K.-A. Mardal and R.~Winther.
\newblock Preconditioning discretizations of systems of partial differential equations.
\newblock {\em Numer. Lin. Alg. Appl.}, 18:1--40, 2011.

\bibitem{MeidnerVexler2008a}
D.~Meidner and B.~Vexler.
\newblock A priori error estimates for space-time finite element discretization of parabolic optimal control problems. Part~I: Problems without control constraints.
\newblock {\em SIAM J. Contr. Optim.}, 47:1150--1177, 2008.

\bibitem{MeidnerVexler2008b}
D.~Meidner and B.~Vexler.
\newblock A priori error estimates for space-time finite element discretization of parabolic optimal control problems. Part~II: Problems with control constraints.
\newblock {\em SIAM J. Contr. Optim.}, 47:1301--1329, 2008.

\bibitem{Merino2020}
P.~Merino and A.~Nenjer.
\newblock Error estimates for the {FEM} approximation of optimal sparse control of elliptic equations with pointwise state constraints and finite-dimensional control space.
\newblock {\em Optim. Control Appl. Meth.}, 41:1451--1476, 2020.

\bibitem{Paige1975}
C.~C. Paige and M.~A. Saunders.
\newblock Solution of sparse indefinite systems of linear equations.
\newblock {\em SIAM J. Numer. Anal.}, 12:617--629, 1975.

\bibitem{Pazy1983}
A.~Pazy.
\newblock {\em Semigroups of Linear Operators and Applications to Partial Differential Equations}.
\newblock Springer-Verlag, New York, 1983.

\bibitem{PearsonStoll2013}
J.~W. Pearson and M.~Stoll.
\newblock Fast iterative solution of reaction-diffusion control problems arising from chemical processes.
\newblock {\em SIAM J. Sci. Comput.}, 35:B987--B1009, 2013.

\bibitem{PorcelliSimonciniTani2015}
M.~Porcelli, V.~Simoncini, and M.~Tani.
\newblock Preconditioning of active-set newton methods for pde-constrained optimal control problems.
\newblock {\em SIAM J. Sci. Comput.}, 37:S472--S502, 2015.

\bibitem{ReedSimon1}
M.~Reed and B.~Simon.
\newblock {\em Methods of Modern Mathematical Physics. Vol. I: Functional Analysis}.
\newblock Academic Press, New York, 1980.

\bibitem{ReesStollWathen2010}
T.~Rees, M.~Stoll, and A.~Wathen.
\newblock All-at-once preconditioning in {PDE}-constrained optimization.
\newblock {\em Kybernetika}, 46:341--360, 2010.

\bibitem{SchielaUlbrich2014}
A.~Schiela and S.~Ulbrich.
\newblock Operator preconditioning for a class of inequality constrained optimal control problems.
\newblock {\em SIAM J. Optim.}, 24:435--466, 2014.

\bibitem{SchoeberlZulehner2007}
J.~Sch{\"o}berl and W.~Zulehner.
\newblock Symmetric indefinite preconditioners for saddle point problems with applications to {PDE}-constrained optimization problems.
\newblock {\em SIAM J. Matrix Anal. Appl.}, 29:752--773, 2007.

\bibitem{Toselli2004}
A.~Toselli and O.~Widlund.
\newblock {\em Domain Decomposition Methods: Algorithms and Theory}.
\newblock Springer, Berlin, Heidelberg, 2004.

\bibitem{Troeltzsch2010}
F.~Tröltzsch.
\newblock {\em Optimal Control of Partial Differential Equations: Theory, Methods, and Applications}.
\newblock AMS, Providence, RI, 2010.

\bibitem{Vexler2025}
B.~Vexler and D.~Meidner.
\newblock {\em Numerical Analysis for Elliptic Optimal Control Problems}.
\newblock Springer, Cham, 2025.

\bibitem{VexlerWollner2008}
B.~Vexler and W.~Wollner.
\newblock Adaptive finite elements for elliptic optimization problems with control constraints.
\newblock {\em SIAM J. Contr. Optim.}, 47:509--534, 2008.

\bibitem{Yosida1980}
K.~Yosida.
\newblock {\em Functional Analysis}.
\newblock Springer, Berlin, Heidelberg, 1980.

\end{thebibliography}

\end{document}